\documentclass[11pt,a4paper]{amsart}
\usepackage[margin=1.09in]{geometry}
\usepackage{amssymb,mathtools,microtype}
\usepackage[hidelinks,colorlinks=true,linkcolor=blue,citecolor=blue,urlcolor=blue]{hyperref}
\hypersetup{pdftitle={Odd girth and Lin--Lu--Yau curvature}}
\newtheorem{theorem}{Theorem}[section]
\newtheorem{lemma}[theorem]{Lemma}
\newtheorem{definition}[theorem]{Definition}
\newtheorem{corollary}[theorem]{Corollary}

\newcommand{\LLY}{\kappa_{\mathrm{LLY}}}
\numberwithin{equation}{section}
\allowdisplaybreaks[2]
\title[Odd girth and Lin--Lu--Yau curvature of graphs]{Odd girth and Lin--Lu--Yau curvature of graphs}

\author{Yurui Tang}
\address{Department of Mathematics, East China Normal University, Shanghai, 200241, China}
\email{tyr2290@163.com}

\author{Zhe You}
\address{School of Mathematics, East China University of Science and Technology, Shanghai, China}
\email{y30231280@mail.ecust.edu.cn}

\date{}
\begin{document}
\begin{abstract}
A classical result of Andr\'asfai, Erd\H{o}s and S\'os gives that for a connected triangle-free nonbipartite graph $G$ of order $n$ with odd girth $g$, its minimum degree is at most $2n/g$.
In this paper, we consider the curvature version. We prove that, for a connected triangle-free nonbipartite graph $G$, the minimum Lin--Lu--Yau curvature of $G$ is at most $2/g$, with the exception of the pentagon.
Equality at $2/g$ holds precisely for the antipodal quotient of the $g$-dimensional hypercube. 
\end{abstract}
\maketitle
\section{Introduction}
All graphs in this paper are finite and simple. Let $G=(V,E)$ be a graph with vertex set $V$ and edge set $E$.
The \emph{odd girth} of $G$ is the length of a shortest odd cycle, which is infinity if no odd cycle exists.
A question is that how much local density forces a graph with no short odd cycle to be bipartite? 
Andr\'asfai, Erd\H{o}s and S\'os \cite{AES} answered this question using minimum degree. 
Denote by $\delta(G)$  the minimum degree of $G$. Their result states that every triangle-free graph $G$ with girth $g$ satisfies
\begin{equation}\label{eq:aes-degree}
        \frac{\delta(G)}{|V(G)|}\le \frac{2}{g}.
\end{equation}
In particular, let $g_0\ge 5$ be odd. If $G$ has odd girth at least
$g_0$ and $\delta(G)>2|V(G)|/g_0$, then $G$ is bipartite.
Chen, Li and Wang~\cite{algebraic connectivity} considered the similar question based on algebraic connectivity.

We ask what bound survives when local density is measured by Lin--Lu--Yau curvature~\cite{LLY}, which is defined based on Ollivier curvature~\cite{ollivier}.
We call ${\LLY}(x,y)$ the Lin-Lu-Yau curvature of an edge $xy$ whenever $x,y$ are adjacent. 
For adjacent vertices, this curvature measures the first-order contraction in the transportation distance between their lazy random-walk distributions. 
It depends on how the neighbors of the two vertices can be matched at small transport cost. 
The precise definition is formulated via the Wasserstein distance between probability measures, see section~\ref{sec:prelim}.

For each edge $xy$ of $G$, denote
\[\kappa_{\min}(G)\coloneqq\inf_{xy\in E(G)}\LLY(x,y).\]

For odd $g\ge5$, let $F_g$ denote the quotient of the hypercube $Q_g$ by the antipodal involution $u\mapsto\bar u$, where $\bar u$ is the coordinatewise complement. 
In the projective-cube convention of \cite[Section~2]{Naserasr}, this is the projective cube of dimension $g-1$. 
The graph $F_5$ is the Clebsch graph.
Our main result is as follows.
\begin{theorem}\label{thm:main}
Let $G$ be a connected, triangle-free, and nonbipartite graph.
Let $g$ be the odd girth of $G$. 
For $G\not\cong C_5$, we have  $\kappa_{\min}(G)\le 2/g$. 
The equality holds if and only if $G\cong F_g$.
\end{theorem}

\begin{corollary}\label{cor:AES}
Let \(g_0\ge5\) be odd and let \(G\) be a connected graph with at least one edge and odd girth at least $g_0$. 
If $\kappa_{\min}(G)>2/g_0$ and $G\not\cong C_5$, then \(G\) is bipartite.
This bound is sharp for every such $g_0$.
\end{corollary}
Our proof lifts a shortest odd cycle to a geodesic in the bipartite double cover and uses equality along geodesics to determine the degrees of the lifted vertices.

Throughout the paper, we use the following notations.
For two vertices $x,y$ in $G$, we denote by $d_G(x,y)$ the distance between $x$ and $y$ in $G$.  
Denote by $ \mathrm{diam}(G)$ the diameter of $G$. 
For any $x$ in $G$, let $N_G(x)$ be the set of neighbors of $x$ and let $d_x\coloneqq|N_G(x)|$ be its degree. 
We use $N_G[x]$ to denote $N_G(x) \cup \{x\}$.
For any vertex subset $S$ of $G$, define $N_G(S)\coloneqq\cup_{x\in S}N_G(x)$.

\section{Preliminaries}\label{sec:prelim}

Before introducing the Lin--Lu--Yau curvature, we first recall the definition of the Wasserstein distance.
\begin{definition}[$L^1$-Wasserstein distance]
     Let $G=(V,E)$ be a locally finite graph, $\mu_1$ and $\mu_2$ be two probability measures on $G$. 
     The {\it $L^1$-Wasserstein distance} $W(\mu_1, \mu_2)$ between $\mu_1$ and $\mu_2$ is defined as
     \begin{align}\label{defi}
         W(\mu_1,\mu_2)=\inf_{\pi}\sum_{u\in V}\sum_{v\in V}d(u,v)\pi(u,v),
     \end{align}
     where the infimum is taken over all the mappings $\pi: V\times V\to [0,1]$ satisfying
     $$\mu_1(u)=\sum\limits_{v\in V}\pi(u,v) \text{ for any}\ u\in V$$
     and
     $$\mu_2(v)=\sum\limits_{u\in V}\pi(u,v) \text{ for any}\ v\in V.$$ 
     Such a mapping is called a {\it transport plan} from $\mu_1$ to $\mu_2$. 
     A transport plan that attains the infimum in \eqref{defi} is called {\it optimal}.
\end{definition}
 Here, for a given idleness parameter $p\in [0,1]$, we consider the particular measure $\mu_x^p$ around a vertex $x\in V$ defined as follows:
    \[\mu_x^p(y)=\left\{
                    \begin{array}{ll}
                      p, & \hbox{if $y=x$;} \\
                      (1-p)/d_x, & \hbox{if $xy\in E$;} \\
                      0, & \hbox{otherwise.}
                    \end{array}
                  \right.
     \]
     
   Based on the probability measure above, two kinds of Ricci curvature on graphs are defined as follows.
\begin{definition}[$p$-Ollivier curvature and Lin--Lu--Yau curvature] 
Let $G=(V,E)$ be a locally finite graph. 
For any two distinct vertices $x,y$ in $G$, the {\it $p$-Ollivier curvature} $\kappa_p(x,y)$, $p\in [0,1]$, is defined as
     \[\kappa_p(x,y)=1-\frac{W(\mu_x^p,\mu_y^p)}{d(x,y)}.\]
The {\it Lin--Lu--Yau curvature} $\LLY(x,y)$ is defined as
     \[\LLY(x,y)=\lim_{p\to 1}\frac{\kappa_p(x,y)}{1-p}.\]
\end{definition}



For any locally finite graph $G$, the  normalized graph Laplacian $\Delta_G$ is defined as $$\Delta_G f(x)\coloneqq\frac{1}{d_x} \sum_{y: xy\in E(G)}(f(y)-f(x)) \quad \text{for any $f: V(G)\to \mathbb{R}$ and any $x\in V(G)$}.$$
 A function $f$ on $V(G)$ is called $1$-Lipschitz if  $|f(x)-f(y)|\leq d_G(x,y)$ holds for any $x,y\in V(G)$, and we denote the set of $1$-Lipschitz functions by $Lip(1)$.
 There is another limit-free formulation of Lin--Lu--Yau curvature, which was given by M\"{u}nch and Wojciechowski~\cite{MW}. 
 \begin{theorem}[Curvature via Laplacian {\cite[Corollary 2.2]{MW}}]\label{Curvature via the Laplacian}
     Let $G$ be a locally finite graph and let $xy$ be an edge. Then
     $$\LLY(x, y)=\inf _{\substack{f:N(x)\cup N(y)\to \mathbb{Z}\\f \in Lip(1) \\ f(y)-f(x)=1}} \left(\Delta_G f(x)-\Delta_G f(y)\right).$$
 \end{theorem}


Fix an edge $xy$ in $G$ with $d_x\ge d_y$.
Define $N_x\coloneqq N_G(x)\setminus N_G[y]$ and $N_y=N_G(y)\setminus N_G[x]$.
Let $H_{xy}=G[N_x,N_y]$ be the bipartite graph with parts $N_x,N_y$, whose edges are precisely the edges of $G$ joining the two parts.
Therefore, for $U\subseteq N_y$, its neighborhood in $H_{xy}$ is
\[
 N_{H_{xy}}(U)=N_G(U)\cap N_x.
\]

Recall the following two lemmas.

\begin{lemma}[{\cite[Corollaries~2--3]{LiLu}}]\label{upper bound}
For every edge $xy\in E(G)$ with $d_x\ge d_y$,
\[
 \LLY(x,y)\le \frac{2+|N_G(x)\cap N_G(y)|}{d_x}.
\]
Equality holds if and only if, for every $S\subseteq N(y)$,
\begin{align}\label{PM}
    \frac{|N_G(S)\cap N_x|}{d_x}
 \ge \frac{|S|}{d_y}-\frac{|S\cap N_G[x]|}{d_x}.
\end{align}
\end{lemma}


\begin{lemma}[{\cite[Theorem~1.1]{Hehl}}]\label{bijection}
Let $G$ be a locally finite graph.
Suppose that $xy$ is an edge with $d_x=d_y=d$. 
Then
\[
 \LLY(x,y)=\frac{1}{d}\left(d+1-\min_{\substack{\sigma:N_y\to N_x\\ \sigma\ \mathrm{bijective}}}\sum_{v\in N_y}d_G \bigl(v,\sigma(v)\bigr)\right).
\]
\end{lemma}


A {\it matching} in a graph is a set of pairwise non-adjacent edges. 
A \emph{perfect matching} is a set of edges that covers each vertex exactly once.
Then we have the following lemma.

\begin{lemma}\label{lem:transport}
Let $G$ be a locally finite graph.
Let $xy\in E(G)$ be an edge contained in no triangle with $d_x\ge d_y$.
Then $\LLY(x,y)\le 2/d_x$, with equality if and only if
\begin{equation}\label{eq:hall}
 \frac{|N_{H_{xy}}(U)|}{d_x}\ge\frac{|U|}{d_y}
 \qquad\text{for every }U\subseteq N_y.
\end{equation}
If $d_x=d_y=d$, then $\LLY(x,y)=2/d$ precisely when $H_{xy}$ has a perfect matching. 
If $H_{xy}$ has no perfect matching,
then $\LLY(x,y)\le 1/d$.
\end{lemma}

\begin{proof}
Since $xy$ lies in no triangle, $|N_G(x)\cap N_G(y)|=0$.
By Lemma~\ref{upper bound}, we have $\LLY(x,y)\le \frac{2}{d_x}$.
Note that $N_G(y)\cap N_G[x]=\{x\}$, $N_y=N_G(y)\setminus\{x\}$ and $N_x=N_G(x)\setminus\{y\}$.
We now simplify its equality condition~\eqref{PM}.

For $S\subseteq N_G(y)$, if $x\notin S$, then $S\subseteq N_y$ and $S\cap N_G[x]=\emptyset$.
Since $N_G(S)\cap N_x=N_{H_{xy}}(S)$, condition~\eqref{PM} becomes exactly \eqref{eq:hall} with $U=S$.

If $x\in S$, then $N_G(S)$ contains $N_G(x)$.
So $N_G(S)\cap N_x=N_x$ and $S\cap N_G[x]=\{x\}$. 
As $|S|\le d_y$, we obtain
\[
 \frac{|S|}{d_y}-\frac{|S\cap N_G[x]|}{d_x}=\frac{|S|}{d_y}-\frac1{d_x}\le 1-\frac1{d_x}=\frac{|N_x|}{d_x}=\frac{|N_G(S)\cap N_x|}{d_x}.
\]
Thus, the equality in the degree bound is equivalent to \eqref{eq:hall} by Lemma~\ref{upper bound}.

For $d_x=d_y=d$,  $\LLY(x,y)=2/d$ is equivalent to $H_{xy}$ has a perfect matching, which follows from Corollary 2 in~\cite{LiLu} directly.
If $H_{xy}$ has no perfect matching,  every bijection in Lemma~\ref{bijection} has at least one pair at distance at least two. 
Thus its total cost is  at least $d$, which gives $d\,\LLY(x,y)\le d+1-d=1$.
\end{proof}



Next, we give a lemma about curvature along a geodesic.

\begin{lemma}\label{lem:geod}
Let $G$ be a locally finite graph.
Let $z_0z_1\cdots z_{\ell-1}z_\ell$ be a geodesic of positive length in $G$.
Then
\begin{equation}\label{eq:geod}
 \sum_{i=0}^{\ell-1}\LLY(z_i,z_{i+1})\le2 .
\end{equation}
If each of these edges has curvature at least $2/\ell$, then each has curvature $2/\ell$.
Moreover, if $G$ is triangle-free, then $d_{z_1}=\ell$.
\end{lemma}

\begin{proof}
Set $f(z)=d_G(z_0,z)$.
It is $1$-Lipschitz and increases by one along every edge of the geodesic. 
By Theorem~\ref{Curvature via the Laplacian},
\[
 \sum_{i=0}^{\ell-1}\LLY(z_i,z_{i+1})
 \le\sum_{i=0}^{\ell-1}\bigl(\Delta_G f(z_i)-\Delta_G f(z_{i+1})\bigr)=1-\Delta_G f(z_\ell)\le2.
\]
The last inequality follows from the triangle inequality.
If every curvature is at least $2/\ell$, then the sum is two. 
Hence each curvature equals $2/\ell$, and each edge inequality is an equality. 
In particular $2/\ell=1-\Delta_G f(z_1)$. 
If $G$ is triangle-free, then  the neighbors of $z_1$ consist of $z_0$ at distance zero and $d_{z_1}-1$ vertices at distance two from $z_0$. 
Thus $\Delta_G f(z_1)=1-2/d_{z_1}$, giving $d_{z_1}=\ell$.
\end{proof}

Taking a diameter geodesic in~\eqref{eq:geod} also gives the  Bonnet--Myers type theorem as follows.
\begin{theorem}[{\cite[Theorem 4.1]{LLY}}]\label{Bonnet-Myers}
    For any \(x, y \in V(G)\), if \(\LLY(x, y) > 0\), then
    \[
    d_G(x, y) \le \frac{2}{\LLY(x, y)} .
    \]
    Moreover, if for any edge \(xy\), \(\LLY(x, y) \ge \kappa > 0\), then $ \mathrm{diam}(G) \le 2/\kappa.$
\end{theorem}

If $\inf\limits_{x\sim y}\LLY(x,y)=2/\mathrm{diam}(G)$, we say that $G$ is a Bonnet--Myers sharp graph.
Cushing, Kamtue, Koolen, Liu, M\"unch and Peyerimhoff~\cite{Rigidity} gave the following characterization.

\begin{theorem}{\cite[Theorem~9.6]{Rigidity}}\label{Rigidity}
    Let $G$ be a $d$-regular Bonnet--Myers sharp graph with $\mathrm{diam}(G)=d$.
    Then $G$ is the hypercube $Q_d$.
\end{theorem}
\section{Double cover and Lin--Lu--Yau curvature}\label{sec:cover}


A \emph{double cover}  of a graph $G$ is a graph $\widehat G$ with a map
\[
    \pi:V(\widehat G)\longrightarrow V(G)
\]
satisfying the following two conditions:
\begin{enumerate}
    \item for every $x\in V(G)$, the \emph{fiber} $\pi^{-1}(x)$ consists of exactly two vertices, called the \emph{lifts} of $x$;
    
    \item for every $x\in V(G)$ and every
    $\hat x\in\pi^{-1}(x)$, the restriction
    \[
        \pi\big|_{N_{\widehat G}(\hat x)}:
        N_{\widehat G}(\hat x)\longrightarrow N_G(x)
    \]
    is a bijection;
\end{enumerate}
The map $\pi$ is called the \emph{covering projection}.

The \emph{bipartite double cover} (or Kronecker cover) of $G$ is the graph
$\widehat G$ defined by
\[
\begin{aligned}
    V(\widehat G)
    &=V(G)\times\{0,1\} \quad\text{and} \quad E(\widehat G)=\bigl\{x^iy^{1-i}:xy\in E(G),\ i\in\{0,1\}\bigr\},
\end{aligned}
\]
where $x^i=(x,i)$ for every $x\in V(G)$ and $i\in\{0,1\}$.
In other words, each vertex $x$ of $G$ is replaced by two vertices $x^0$ and $x^1$, and each edge $xy$ of $G$ is replaced by the two edges $x^0y^1$ and $x^1y^0$.
Clearly, $\widehat G$ is a bipartite graph with bipartition $(V(G)\times\{0\},V(G)\times\{1\})$.
Define the projection $\pi:V(\widehat G)\to V(G)$ by $\pi(x^i)=x$. 
Then $\pi^{-1}(x)=\{x^0,x^1\}$ and
\[
    N_{\widehat G}(x^i)
    =\bigl\{y^{1-i}:y\in N_G(x)\bigr\}.
\]
Therefore, the restriction of $\pi$ to $N_{\widehat G}(x^i)$ is a bijection onto $N_G(x)$.
In particular, $\widehat G$ is a double cover of $G$ and $d_{x^0}=d_{x^1}=d_x$.

Let $W=(v_0,v_1,\ldots,v_m)$ be a walk in $G$.
A walk $\widehat W=(\hat v_0,\hat v_1,\ldots,\hat v_m)$ in $\widehat G$ is called a \emph{lift} of $W$ if $ \pi(\hat v_j)=v_j$ for $0\le j\le m$.
Since $\pi$ induces a bijection between the corresponding neighborhoods, each successive vertex $\hat v_{j+1}$ is uniquely determined by $\hat v_j$ once $\hat v_0$ is fixed.
Thus every walk in $G$ admits a unique lift for each choice of its initial vertex.
More precisely, if $\hat v_0=v_0^i$ for some $i\in\{0,1\}$,
then
\[
    \hat v_j=
    \begin{cases}
        v_j^i, & \text{if $j$ is even},\\
        v_j^{1-i}, & \text{if $j$ is odd}.
    \end{cases}
\]
In particular, every odd closed walk based at $x$ lifts to a walk from $x^0$ to $x^1$.

It is known that  $\widehat G$ is connected for connected nonbipartite $G$~\cite{Kronecker}.

Let $g$ be the odd girth of $G$.
Fix $x\in V(G)$.
Every odd closed walk in $G$ based at $x$ lifts to a walk from $x^0$ to $x^1$ in $\widehat G$.
Conversely, since $x^0$ and $x^1$ belong to different parts of $\widehat G$, every walk from $x^0$ to $x^1$ has odd length and projects to an odd closed walk in $G$ based at $x$.
Since both projection and lifting preserve the length of a walk, we obtain
\[
    d_{\widehat G}(x^0,x^1) =\min\bigl\{|W|: W\text{ is an odd closed walk in }G
    \text{ based at }x\bigr\},
\]
where $|W|$ denotes the length of $W$.

Note that every odd closed walk $W$ in $G$ contains an odd cycle $C$. 
Then $ |W|\geq |C|\geq g$.
Consequently,
\begin{equation}\label{eq:fiber}
    d_{\widehat G}(x^0,x^1)\geq g
    \qquad\text{for every }x\in V(G).
\end{equation}
The equality holds if and only if $x$ lies on a shortest odd cycle of $G$.


We now compare the Lin--Lu--Yau curvature of an edge in
$G$ with that of its two lifts in $\widehat G$.

\begin{lemma}\label{lem:lift}
Let $G$ be a triangle-free graph.
Let $xy$ be an edge in $G$, and let $\hat x\hat y$ be a lift of $xy$ in $\widehat G$, where $\widehat G$ is the bipartite double cover of $G$ with projection $\pi$. 
Suppose that one of the following conditions holds:
\begin{enumerate}
\item $xy$ is contained in no cycle of length $5$;
\item $\LLY(x,y)=2/\max\{d_x,d_y\}$.
\end{enumerate}
Then $\LLY(\hat x,\hat y)=\LLY(x,y)$.
\end{lemma}

\begin{proof}
Without loss of generality, we may assume that $\hat x=x^0$ and $\hat y=y^1$.
Recall that
\[
    N_x=N_G(x)\setminus\{y\},
    \quad \text{ and }\quad
    N_y=N_G(y)\setminus\{x\}.
\]
Since $G$ is triangle-free, we have
$N_G(x)\cap N_G(y)=\emptyset$.
By the definition of the bipartite double cover,
\[
\begin{aligned}
    N_{\widehat G}(x^0)=\{y^1\}\cup\{u^1:u\in N_x\} \quad \text{and} \quad N_{\widehat G}(y^1)=\{x^0\}\cup\{v^0:v\in N_y\}.
\end{aligned}
\]
In particular, $d_{x^0}=d_x$ and $d_{y^1}=d_y$
Moreover, for every $u\in N_x$ and $v\in N_y$,
\begin{equation}\label{eq:lift-adjacency}
    u^1v^0\in E(\widehat G)
    \quad\Longleftrightarrow\quad
    uv\in E(G).
\end{equation}

\medskip
\noindent\textit{Case 1.}
Suppose that $xy$ is contained in no cycle of length five.

We first show that the restriction of the projection $\pi$ to $N_{\widehat G}(x^0)\cup N_{\widehat G}(y^1)$ is an isometry onto $N_G(x)\cup N_G(y)$.
We consider the following three possibilities.

\smallskip
\noindent
(i) For every $u\in N_x$ and $v\in N_y$, we have
\[
\begin{aligned}
    d_{\widehat G}(x^0,u^1)
    &=d_G(x,u)=1,\\
    d_{\widehat G}(y^1,v^0)
    &=d_G(y,v)=1,\\
    d_{\widehat G}(x^0,y^1)
    &=d_G(x,y)=1.
\end{aligned}
\]
Since $G$ is triangle-free, neither $uy$ nor $vx$ is an edge of $G$.
Hence
\[
\begin{aligned}
    d_{\widehat G}(y^1,u^1)=d_G(y,u)=2 \quad \text{and}\quad d_{\widehat G}(x^0,v^0)=d_G(x,v)=2.
\end{aligned}
\]

\smallskip
\noindent
(ii) Let $u,u'\in N_x$ be distinct.
Since $G$ is triangle-free, $uu'\notin E(G)$.
As $u$ and $u'$ have the common neighbor $x$, we obtain $d_G(u,u')=2$.
On the other hand, $u^1$ and $(u')^1$ belong to the same part of $\widehat G$ and have the common neighbor $x^0$.
Hence
\[
    d_{\widehat G}(u^1,(u')^1)
    =2=d_G(u,u').
\]
Similarly, for any two distinct vertices $v,v'\in N_y$,
\[
    d_{\widehat G}(v^0,(v')^0)
    =2=d_G(v,v').
\]

\smallskip
\noindent
(iii) Let $u\in N_x$ and $v\in N_y$.
Since $uxyv$ is a path of length three in $G$, we have $1\leq d_G(u,v)\leq 3$.
If $uv\in E(G)$, then \eqref{eq:lift-adjacency} gives
\[
    d_{\widehat G}(u^1,v^0)=1=d_G(u,v).
\]

Now suppose that $uv\notin E(G)$.
We claim that $d_G(u,v)=3$.
Otherwise, $d_G(u,v)=2$, and hence there exists a vertex $w\in N_G(u)\cap N_G(v)$.
Since $G$ is triangle-free, we have $vx,uy\notin E(G)$, which implies that $w\notin\{x,y\}$.
It follows that $xuwvyx$ is a cycle of length five containing $xy$, a contradiction.
Therefore, $d_G(u,v)=3$.

By \eqref{eq:lift-adjacency}, $u^1$ and $v^0$ are nonadjacent in $\widehat G$.
Since they belong to different parts of the bipartite graph $\widehat G$, $d_{\widehat G}(u^1,v^0)$ is odd.
Moreover, $u^1x^0y^1v^0$ is a path of length three in $\widehat G$.
Thus, 
\[
    d_{\widehat G}(u^1,v^0)=3=d_G(u,v).
\]

Combining (i)--(iii), we obtain
\[
    d_{\widehat G}(\hat u,\hat v)
    =d_G\bigl(\pi(\hat u),\pi(\hat v)\bigr)
\]
for all $\hat u,\hat v\in N_{\widehat G}(x^0)\cup N_{\widehat G}(y^1)$.

We now apply Theorem~\ref{Curvature via the Laplacian}.
For every $1$-Lipschitz function $f$ on $N_G(x)\cup N_G(y)$ satisfying $f(x)=0$ and $f(y)=1$, define $\hat f(\hat u)=f(\pi(\hat u))$ for $\hat u\in N_{\widehat G}(x^0)\cup N_{\widehat G}(y^1)$.
Since $\pi$ preserves all distances on these sets, $\hat f$ is also $1$-Lipschitz and satisfies $\hat f(x^0)=0$ and $\hat f(y^1)=1$.
Conversely, every such function $\hat f$ arises uniquely from a function $f$ in this way, since the restriction of $\pi$ is a bijection preserving distances.

By the neighborhood bijections, we have
\[
\begin{aligned}
    \Delta_{\widehat G}\hat f(x^0)
    &=\frac{1}{d_{x^0}}
      \sum_{\hat u\in N_{\widehat G}(x^0)}
      \bigl(\hat f(\hat u)-\hat f(x^0)\bigr)\\
    &=\frac{1}{d_x}
      \sum_{u\in N_G(x)}
      \bigl(f(u)-f(x)\bigr)\\
    &=\Delta_G f(x).
\end{aligned}
\]
Similarly, $\Delta_{\widehat G}\hat f(y^1) =\Delta_G f(y)$.
By Theorem~\ref{Curvature via the Laplacian}, we have
\[
\begin{aligned}
    \kappa_{\mathrm{LLY}}(x^0,y^1)
    &=\inf_{\hat f}
      \bigl\{
      \Delta_{\widehat G}\hat f(x^0)
      -\Delta_{\widehat G}\hat f(y^1)
      \bigr\}\\
    &=\inf_f
      \bigl\{
      \Delta_G f(x)-\Delta_G f(y)
      \bigr\}\\
    &=\kappa_{\mathrm{LLY}}(x,y).
\end{aligned}
\]

\medskip
\noindent\textit{Case 2.}
Suppose that
\[
    \kappa_{\mathrm{LLY}}(x,y)
    =\frac{2}{\max\{d_x,d_y\}}.
\]
Without loss of generality, we may assume that $d_x\geq d_y$.

Recall that $H_{xy}$ is the bipartite graph with bipartition $(N_x,N_y)$ whose edges are precisely the edges of $G$ joining $N_x$ and $N_y$.
Similarly, $H_{x^0y^1}$ is the bipartite graph with bipartition
\[
    \bigl(\{u^1:u\in N_x\},
          \{v^0:v\in N_y\}\bigr).
\]
It follows from \eqref{eq:lift-adjacency} that $H_{x^0y^1}\cong H_{xy}$.

By Lemma~\ref{lem:transport} and the assumption  $\kappa_{\mathrm{LLY}}(x,y)=2/d_x$, we have
\[
    \frac{|N_{H_{xy}}(U)|}{d_x}
    \geq \frac{|U|}{d_y}
    \qquad\text{for every }U\subseteq N_y.
\]
For each $U\subseteq N_y$, let $\widehat U=\{v^0:v\in U\}$.
Then
\[
    N_{H_{x^0y^1}}(\widehat U)=\{u^1:u\in N_{H_{xy}}(U)\}.
\]
Therefore,
\[
\begin{aligned}
    \frac{|N_{H_{x^0y^1}}(\widehat U)|}{d_{x^0}}=\frac{|N_{H_{xy}}(U)|}{d_x}\geq\frac{|U|}{d_y}=\frac{|\widehat U|}{d_{y^1}}.
\end{aligned}
\]
Since every subset of $N_{\widehat G}(y^1)\setminus\{x^0\}$ can be written in the form $\widehat U$, the equality criterion in Lemma~\ref{lem:transport} also holds for the edge $x^0y^1$ in $\widehat G$.
Applying Lemma~\ref{lem:transport} again, we obtain
\[
    \kappa_{\mathrm{LLY}}(x^0,y^1)
    =\frac{2}{d_{x^0}}
    =\frac{2}{d_x}
    =\kappa_{\mathrm{LLY}}(x,y).
\]
This completes the proof.
\end{proof}

By Lemma \ref{lem:lift}, for a triangle-free graph, if an edge does not lie in a cycle of length five, then lifting preserves its curvature. 
Then we consider the edges that lie in a cycle of  length five. 
For the case of $G\cong C_5$, each edge of $G$ has curvature $1/2$ and each edge of  $\widehat G=C_{10}$ has curvature $0$. Thus, $C_5$ can lose curvature when lifted.
For the other case $G\not\cong C_5$, we have the following lemma.

\begin{lemma}\label{lem:five}
Let $G$ be a connected triangle-free graph with $G\not\cong C_5$, and let $C$ be a cycle of length five in $G$.
If every edge of $C$ has curvature at least $2/5$, then each edge of $C$ and both of its lifts in the bipartite double cover have curvature $2/5$, and every vertex of $C$ has degree five.
\end{lemma}

\begin{proof}
Let $xy\in E(C)$. 
We first claim that if some vertex $v\in N_y$ has no neighbor in $N_x$, then $\LLY(x,y)\le 1/d_x$.
Suppose that $v$ is such a vertex. 
Let 
$$f(z)=\min_{u\in \{x\}\cup N_x}d(z,u).$$ 
Then $f$ is $1$-Lipschitz.
We have $f(y)=1$ and $f(u)=0$ for every $u\in\{x\}\cup N_x$.
Since $G$ is triangle-free, $N_G(x)=N_x\cup\{y\}$ and $N_G(y)=N_y\cup\{x\}$. 
In particular, $\Delta_G f(x)=1/d_x$.

Since $N_y\cap N_G[x]=\emptyset$, we have $f(w)\ge 1$ for every $w\in N_y$. 
The vertex $v$ has no neighbor in $\{x\}\cup N_x$, and $vyx$ is a path of length two. Thus $f(v)=2$.
Since $f(x)+f(v)=2f(y)$, we have
\[
d_y\Delta_G f(y)
=\sum_{w\in N_y\setminus\{v\}}\bigl(f(w)-1\bigr)\ge 0.
\]
By Theorem~\ref{Curvature via the Laplacian}, we have $\LLY(x,y)\le \Delta_G f(x)-\Delta_G f(y)\le 1/d_x$.

Let $C=v_0v_1v_2v_3v_4v_0$, with subscripts taken modulo five.
Since $G$ is triangle-free, $C$ has no chord. Since $G$ is connected and $G\not\cong C_5$, some vertex of $C$ has degree at least three.
For any $i$ with $d_{v_i}\ge 3$, both edges $v_iv_{i+1}$ and $v_iv_{i-1}$ have curvature at least $2/5>1/d_{v_i}$.
By the claim with $x=v_i$, $y=v_{i+1}$ and $v=v_{i+2}$, the vertices $v_i$ and $v_{i+2}$ have a common neighbor other than $v_{i+1}$.
Similarly, $v_i$ and $v_{i-2}$ have a common neighbor other than $v_{i-1}$. 
Since $C$ has no chord, both common neighbors lie outside
$V(C)$. If they were the same vertex, that vertex together with $v_{i+2}$ and $v_{i-2}$ would form a triangle, a contradiction.
Hence $d_{v_i}\ge 4$ and $d_{v_{i+2}}\ge 3$.
Since repeatedly adding two modulo five reaches every subscript, we conclude that every vertex of $C$ has degree at least four.

By Lemma~\ref{lem:transport}, for every $xy\in E(C)$ we have $2/5\le \LLY(x,y)\le 2/\max\{d_x,d_y\}$. 
Thus every vertex of $C$ has degree four or five. 
If $\max\{d_x,d_y\}=5$, then $\LLY(x,y)=2/5$. 
If $d_x=d_y=4$, then $\LLY(x,y)=1/2$ by Lemma~\ref{lem:transport}, since the alternative $\LLY(x,y)\le 1/4$ contradicts the hypothesis. 
In either case, $\LLY(x,y)=2/\max\{d_x,d_y\}$. 
By Lemma~\ref{lem:lift}, lifting preserves the curvature of every edge of $C$.

Let $\widehat P=v_0^0v_1^1v_2^0v_3^1v_4^0v_0^1$ be the lift of $C$ starting at $v_0^0$. 
Since $G$ is triangle-free and contains $C$, its odd girth is five. 
By \eqref{eq:fiber}, we have $d_{\widehat G}(v_0^0,v_0^1)\ge 5$. 
Since $\widehat P$ has length five, it is a geodesic in $\widehat G$.

Since $\widehat G$ is bipartite and each edge of $\widehat P$ has curvature at least $2/5$, Lemma~\ref{lem:geod} implies that every edge of $\widehat P$ has curvature $2/5$ and $d_{v_1^1}=5$.
Since lifting preserves the curvature of every edge of $C$ and the degree of every vertex, we have $\LLY(x,y)=2/5$ for every $xy\in E(C)$ and $d_{v_1}=5$. 
By cyclically relabeling $C$, we conclude that every vertex of $C$ has degree five.
\end{proof}
\section{Proof of the main result}\label{sec:rigidity}

\begin{proof}[Proof of Theorem~\ref{thm:main}]
Suppose that $G\not\cong C_5$, and let $\widehat G$ be the bipartite double cover of $G$. 
Since $G$ is connected and nonbipartite, $\widehat G$ is connected.

We first show that $\kappa_{\min}(G)\le 2/g$.
Suppose that $g\ge 7$. 
Since $G$ contains no cycle of length five, lifting preserves the curvature of every edge of $G$ by Lemma~\ref{lem:lift}. 
Let $C=v_0v_1\cdots v_{g-1}v_0$ be a shortest odd cycle of $G$, and let $\widehat P$ be its lift starting at $v_0^0$.
Since $g$ is odd, $\widehat P$ is a path of length $g$ ending at $v_0^1$. 
By \eqref{eq:fiber}, it is a geodesic in $\widehat G$.
By Lemma~\ref{lem:geod} and the preservation of curvature under lifting, we have
\[
g\kappa_{\min}(G)
\le \sum_{xy\in E(C)}\LLY(x,y)
= \sum_{\hat x\hat y\in E(\widehat P)}\LLY(\hat x,\hat y)
\le 2.
\]
Thus $\kappa_{\min}(G)\le 2/g$.

Now suppose that $g=5$. 
Suppose to the contrary that $\kappa_{\min}(G)>2/5$, and let $C$ be a cycle of length five.
Since every edge of $C$ has curvature greater than $2/5$, by Lemma~\ref{lem:five}, we obtain  that every edge of $C$ has curvature $2/5$, a contradiction. 
Thus $\kappa_{\min}(G)\le 2/5$.

Next, we show that equality implies $G\cong F_g$.
Suppose that $\kappa_{\min}(G)=2/g$.
By Lemma~\ref{lem:lift}, lifting preserves the curvature of every edge contained in no cycle of length five. 
If $G$ contains a cycle of length five, then $g=5$ and $\kappa_{\min}(G)=2/5$. 
By Lemma~\ref{lem:five}, lifting also preserves the curvature of every edge that lies on a cycle of length five. 
Thus $\kappa_{\min}(\widehat G)=\kappa_{\min}(G)=2/g$.
By Theorem~\ref{Bonnet-Myers}, we have $\operatorname{diam}(\widehat G)\le g$. 
Since $d_{\widehat G}(x^0,x^1)\ge g$ for every $x\in V(G)$ by
\eqref{eq:fiber}, it follows that
\begin{equation}\label{eq:fiber-equality}
d_{\widehat G}(x^0,x^1)=\operatorname{diam}(\widehat G)=g
\qquad\text{for every }x\in V(G).
\end{equation}

Let $y\in V(G)$ and choose $x\in N_G(y)$. 
Since $x^0y^1\in E(\widehat G)$, the triangle inequality and~\eqref{eq:fiber-equality} imply that
$g-1\le d_{\widehat G}(y^1,x^1)\le g$.
Since $y^1$ and $x^1$ belong to the same part of $\widehat G$ and $g$ is odd, we have $d_{\widehat G}(y^1,x^1)=g-1$.
Let $P$ be a shortest $(y^1,x^1)$-path in $\widehat G$.
The walk obtained by following the edge $x^0y^1$ and then $P$ has length $g$. 
By \eqref{eq:fiber-equality}, it is an $(x^0,x^1)$-geodesic. 
Since $\widehat G$ is bipartite and each edge of this geodesic has curvature at least $2/g$, by Lemma~\ref{lem:geod}, $d_{y^1}=g$. 
Since $d_{y^0}=d_{y^1}$ for every $y\in V(G)$, the graph $\widehat G$ is $g$-regular.

Thus $\widehat G$ is a connected $g$-regular graph of diameter $g$ with minimum curvature $2/g$. 
By Theorem~\ref{Rigidity}, we have $\widehat G\cong Q_g$.
In $Q_g$, the antipodal vertex $\bar u$ is the unique vertex at distance $g$ from $u$. 
By \eqref{eq:fiber-equality}, each fiber $\{x^0,x^1\}$ corresponds under this isomorphism to a pair of antipodal vertices of $Q_g$. 
Since $G$ is obtained from $\widehat G$ by identifying the two vertices in each fiber, we have $G\cong F_g$.

Finally, we show that $F_g$ attains equality.
Let $g\ge 5$ be odd. 
Then $F_g$ is connected $g$-regular graph with odd girth $g$, see~\cite{folded cube}.
For each $u\in V(Q_g)$, let $[u]=\{u,\bar u\}$, and let $u^{(i)}$ denote the vertex obtained from $u$ by changing its $i$-th coordinate. 
Since the antipodal map is an automorphism of $Q_g$, the neighbors of $[u]$ in $F_g$ are precisely the classes $[u^{(i)}]$ for $1\le i\le g$.
Since any two distinct neighbors of $u$ in $Q_g$ are at distance two and antipodal vertices are at distance $g$, these classes are distinct. 
 Thus the quotient map induces a bijection on each neighborhood.


Let $[u][v]\in E(F_g)$ and choose representatives such that $v=u^{(i)}$. 
For every $j\ne i$, the vertices $u^{(j)}$ and $v^{(j)}$ differ only in coordinate $i$. 
Thus their classes are adjacent in $F_g$. 
By the neighborhood bijections, the classes $[u^{(j)}]$ for $j\ne i$ are precisely the neighbors of $[u]$ other than $[v]$, and the classes $[v^{(j)}]$ for $j\ne i$ are precisely the neighbors of $[v]$ other than $[u]$.
Since $F_g$ is triangle-free, these two sets are disjoint.
Hence the edges $[u^{(j)}][v^{(j)}]$ for $j\ne i$ form a perfect matching in $H_{[u][v]}$. 
By Lemma~\ref{lem:transport}, we have $\LLY([u],[v])=2/g$. Since $[u][v]$ was arbitrary, $\kappa_{\min}(F_g)=2/g$.
\end{proof}


\medskip
\noindent\textbf{AI declaration.} AI was used as an auxiliary tool in preparing this manuscript.

\end{document}